\documentclass[10pt]{amsart}

\usepackage{cmap}
\usepackage[T1]{fontenc}
\usepackage[utf8]{inputenc}
\usepackage[english]{babel}

\usepackage{amsmath,amsthm,amssymb}
\usepackage{mathtools}

\usepackage{csquotes}
\usepackage[style=gost-numeric,giveninits=true, doi=false,isbn=false,url=false,eprint=false, defernumbers=true, maxbibnames=99]{biblatex}
\theoremstyle{plain}
\newtheorem{theorem}{Theorem}[section]
\newtheorem{proposition}[theorem]{Proposition}
\newtheorem{corollary}[theorem]{Corollary}
\newtheorem{lemma}[theorem]{Lemma}
\newtheorem*{theorem*}{Theorem}
\newtheorem*{proposition*}{Proposition}
\newtheorem*{corollary*}{Corollary}
\newtheorem*{lemma*}{Lemma}

\theoremstyle{definition}
\newtheorem{definition}[theorem]{Definition}
\newtheorem{example}[theorem]{Example}
\newtheorem{problem}[theorem]{Problem}

\theoremstyle{remark}

\numberwithin{equation}{section}

\title{Circular orderability of direct products and left-orderability}
\author{Maxim~Ivanov}
\address{Sobolev Institute of Mathematics, 630090 Novosibirsk, Russia}
\email{m.ivanov2@g.nsu.ru}
\thanks{The work was performed according to the Government research assignment for IM SB RAS, project FWNF-2026-0031}

\begin{document}
\begin{abstract}
We establish a criterion for left-orderability of groups
based on additive families of lifting obstructions
associated with circular orderings. Using the finiteness
of cohomology classes represented by uniformly bounded
integral cocycles on finitely presented groups, we prove
that a group is left-orderable if and only if all its finite
direct powers are circularly orderable, answering a question
of Clay and Ghaswala. Cubical diagrams of groups provide
a natural construction of such additive families and allow
us to obtain quantitative criteria for left-orderability.
As an application, we introduce numerical invariants of
knots arising from circular orderability of direct powers
of fundamental groups of cyclic branched coverings.
For double branched coverings, we obtain estimates in
terms of the determinant and the crossing number of a knot.
\end{abstract}
\maketitle

\section{Introduction}
\label{sec:introduction}

A group $G$ is called left-orderable if it admits a strict
total ordering $<$ which is invariant under left
multiplication, i.e.
\[
g_1<g_2 \quad\Longleftrightarrow\quad hg_1<hg_2
\]
for all $g_1,g_2,h\in G$. While a left ordering describes
the relative position of pairs of elements on a line,
a circular ordering describes the orientation of triples
of elements on a circle.

A circular ordering of a group $G$ is a function
\[
o\colon G\times G\times G\to\{-1,0,1\}
\]
satisfying the following conditions:
\begin{enumerate}
    \item $o(g_1,g_2,g_3)=0$ if and only if at least
    two of the elements $g_1,g_2,g_3$ coincide;

    \item for all $g_1,g_2,g_3,g_4\in G$,
    \[
    \begin{aligned}
    o(g_2,g_3,g_4)-o(g_1,g_3,g_4)
    +o(g_1,g_2,g_4)-o(g_1,g_2,g_3)=0;
    \end{aligned}
    \]

    \item $o$ is invariant under left multiplication, i.e.
    \[
    o(hg_1,hg_2,hg_3)=o(g_1,g_2,g_3)
    \]
    for all $g_1,g_2,g_3,h\in G$.
\end{enumerate}
A group admitting a circular ordering is called
circularly orderable.

For countable groups, these notions admit a dynamical
interpretation: a group $G$ is left-orderable if and only
if it embeds into $\operatorname{Homeo}_+(\mathbb R)$,
and circularly orderable if and only if it embeds into
$\operatorname{Homeo}_+(S^1)$.

Every left ordering induces a circular ordering by putting
$o(g_1,g_2,g_3)=1$ whenever
\[
g_1<g_2<g_3,\qquad
g_2<g_3<g_1,\qquad\text{or}\qquad
g_3<g_1<g_2,
\]
$o(g_1,g_2,g_3)=0$ whenever at least two of the elements
coincide, and $o(g_1,g_2,g_3)=-1$ otherwise.
Thus every left-orderable group is circularly orderable.
The converse, however, does not hold. For instance,
every finite cyclic group is circularly orderable,
whereas every nontrivial left-orderable group is infinite.
This gives rise to the problem of finding conditions
under which a circularly orderable group is left-orderable.

In \cite{BellClayGhaswala2021}, Bell, Clay and Ghaswala
proved that a group $G$ is left-orderable if and only if
the direct product $G\times\mathbb Z/n\mathbb Z$ is
circularly orderable for every positive integer $n$.
Unlike left-orderability, circular orderability is not
preserved under taking direct products. In their subsequent
paper \cite{ClayGhaswala2021}, Clay and Ghaswala studied
circular orderability of direct products and posed the
following question.

\begin{problem}[\cite{ClayGhaswala2021}, Question~5.8]
Does there exist a non-left-orderable group $G$ such that
$G^n$ is circularly orderable for every $n\in\mathbb N$?
\end{problem}

The authors gave a negative answer to this question for
finitely generated amenable groups with finite abelianization.
In the present paper, we give a negative answer to this
question for arbitrary groups, thereby establishing another
criterion for left-orderability in terms of circular
orderability of direct products.

\begin{theorem*}
A group $G$ is left-orderable if and only if $G^n$ is
circularly orderable for every positive integer $n$.
\end{theorem*}

Our approach is based on the study of lifting properties
of homomorphisms along central extensions associated
with circular orderings. We use the cohomological
description of circular orderings in terms of normalized
integral $2$-cocycles, which we recall in Section~2.
A circular ordering represented by a cocycle $c$ of
a group $Q$ determines a central extension
\[
1\longrightarrow\mathbb Z\longrightarrow
\widetilde Q_c\xrightarrow{p}Q\longrightarrow1,
\]
where $\widetilde Q_c$ is left-orderable. Given a homomorphism
$f\colon G\to Q$ with left-orderable kernel, the existence
of a lifting of $f$ along $p$ implies that $G$ is
left-orderable. Thus, the problem of establishing
left-orderability of $G$ reduces to finding a homomorphism
with left-orderable kernel whose lifting obstruction
\[
f^*[c]\in H^2(G;\mathbb Z)
\]
vanishes.

The main idea of the present paper is to consider families
of homomorphisms to circularly ordered groups and study
relations between their lifting obstructions. Suppose that for every nonempty subset
$S\subseteq[n]=\{1,\ldots,n\}$ we are given a
homomorphism from $G$ to a circularly ordered group
with left-orderable kernel. Denote the corresponding lifting obstructions by
$\omega_S\in H^2(G;\mathbb Z)$ and suppose that
they satisfy the additivity relations
\[
\omega_S=\sum_{i\in S}\omega_{\{i\}}.
\]
If these classes belong to a fixed finite set, then,
for sufficiently large $n$, the pigeonhole principle
ensures that two of the classes
\[
0,\quad\omega_{\{1\}},\quad\omega_{\{1,2\}},
\quad\ldots,\quad\omega_{[n]}
\]
coincide. By additivity, the difference of these two
classes is the lifting obstruction associated with
one of our homomorphisms. We thus obtain a homomorphism
admitting a lifting, which implies left-orderability
of $G$.

The key observation is that although the second cohomology
group of a finitely presented group need not be finite,
only finitely many of its cohomology classes can be
represented by integral $2$-cocycles with a given uniform
bound. Since circular ordering cocycles take values in
$\{0,1\}$, the corresponding lifting obstructions satisfy
this finiteness condition. Thus, for finitely presented
groups, the existence of sufficiently large families of
homomorphisms satisfying the above additivity relations
implies left-orderability.

For an arbitrary group $G$, we apply the same argument
to the images of the obstruction classes under
homomorphisms
\[
u^*\colon H^2(G;\mathbb Z)\longrightarrow H^2(P;\mathbb Z)
\]
induced by homomorphisms $u\colon P\to G$ from finitely
presented groups. The fact that failure of left-orderability
can be detected by finitely many relations allows us to
deduce left-orderability of $G$ from the vanishing of
these pulled-back obstructions.

A natural source of families of homomorphisms satisfying
the above additivity relations is provided by cubical diagrams
of groups. Given a circularly ordered group $(Q,c)$, consider
an $n$-dimensional cube of its subgroups $Q_S$, indexed by
subsets $S\subseteq[n]=\{1,\ldots,n\}$, with the structure
maps given by inclusions
\[
Q_S\hookrightarrow Q_T,\qquad S\subseteq T.
\]
The circular ordering $c$ of $Q$ induces a circular ordering
$c_S$ of each subgroup $Q_S$.

One of the key observations of the present paper is that
ordering extensions preserve commutativity: lifts of commuting
elements along an ordering extension commute. Using this
property, we show that given homomorphisms
\[
f_i\colon G\to Q_{\{i\}},\qquad i\in[n],
\]
with \[
[f_i(g),f_j(h)]=e
\]
for all distinct $i,j\in[n]$ and all $g,h\in G$, the homomorphisms
\[
f_S\colon G\to Q_S,\qquad
f_S(g)=\prod_{i\in S}f_i(g),
\]
satisfy the additivity relations
\[
f_S^*[c_S]=\sum_{i\in S}f_i^*[c_{\{i\}}].
\]
Provided that the kernel of $f_S$ is left-orderable for
every nonempty subset $S\subseteq[n]$, this construction
gives a family of homomorphisms satisfying the conditions
described above.

In particular, if the direct product $G^n$ is circularly
orderable, we can consider the cube of its coordinate
subgroups
\[
Q_S=\prod_{i\in S}G
\]
together with the diagonal embeddings
\[
f_S\colon G\hookrightarrow Q_S,\qquad
g\mapsto(g)_{i\in S},
\]
for every nonempty subset $S\subseteq[n]$.
Since the coordinate subgroups commute elementwise,
the corresponding lifting obstructions satisfy the required
additivity relations. Moreover, all the homomorphisms $f_S$
have trivial kernels. Thus, circular orderability of
arbitrarily large direct powers of $G$ provides arbitrarily
large families of homomorphisms satisfying the conditions
of our criterion, implying that $G$ is left-orderable.

The paper is organized as follows. In Section~2, we recall
the cohomological description of circular orderings and
establish additivity of lifting obstructions for homomorphisms
with commuting images. In Section~3, we prove a finiteness
result for uniformly bounded families of cocycles and
establish a general criterion for left-orderability.
In Section~4, we consider cubical diagrams of groups as
a source of additive families of lifting obstructions.
In Section~5, we apply our criterion to direct products
and obtain quantitative estimates under additional
cohomological assumptions. Finally, in Section~6, we
introduce numerical invariants of knots associated with
their cyclic branched coverings and obtain estimates
in terms of the determinant and the crossing number.

\section{Circular orderings and ordering extensions}
Throughout the paper, we denote the identity element
of a multiplicative group by $e$ and use the commutator
convention $[g,h]=ghg^{-1}h^{-1}$. When considering group cohomology
with coefficients in $\mathbb Z$, we regard $\mathbb Z$
as a trivial $G$-module.

Recall that left-orderability is preserved under taking
subgroups, direct products and group extensions.
For an introduction to left and circular orderings of groups,
we refer to \cite{ClayRolfsen2016,ClayGhaswala2021}.

\begin{definition}
A function $c\colon G\times G\to\mathbb Z$ is called
a normalized $2$-cocycle if
\[
c(g,h)+c(gh,k)=c(h,k)+c(g,hk)
\]
and
\[
c(e,g)=c(g,e)=0
\]
for all $g,h,k\in G$.
\end{definition}

Every such cocycle determines a cohomology class
$[c]\in H^2(G;\mathbb Z)$.

\begin{definition}
A circular ordering of a group $G$ is a normalized
$2$-cocycle $c\colon G\times G\to\mathbb Z$ satisfying
the following conditions:
\begin{enumerate}
    \item $c(g,h)\in\{0,1\}$ for all $g,h\in G$;
    \item $c(g,g^{-1})=1$ for all $g\in G\setminus\{e\}$.
\end{enumerate}
\end{definition}

A group admitting a circular ordering is called
circularly orderable. The above cohomological description
of circular orderings is equivalent to the description
in terms of orientations of triples of elements
(see \cite[Section~2]{ClayGhaswala2021}).

\begin{definition}
Let $c$ be a normalized $2$-cocycle of a group $G$.
Denote by $\widetilde G_c$ the group whose underlying set
is $\mathbb Z\times G$ and whose multiplication is given by
\[
(m,g)(n,h)=(m+n+c(g,h),gh).
\]
The corresponding central extension
\[
1\longrightarrow\mathbb Z
\xrightarrow{\iota}\widetilde G_c
\xrightarrow{p}G\longrightarrow1,
\]
where 
\[
\iota(n)=(n,e),\qquad p(n,g)=g
\] represents the
cohomology class $[c]\in H^2(G;\mathbb Z)$.
If $c$ is a circular ordering of $G$, we call this
extension an ordering extension.
\end{definition}

Recall that the group $\widetilde G_c$ associated with
a circular ordering $c$ is left-orderable
(see \cite[Construction~2.5]{ClayGhaswala2021}).

Throughout the paper, we denote by $z=(1,e)$ the
distinguished generator of $\ker p$ and by
$s\colon G\to\widetilde G_c$ the section given by
$s(g)=(0,g)$. By definition of multiplication in
$\widetilde G_c$, we have
\[
s(g)s(h)=z^{c(g,h)}s(gh).
\]

\begin{definition}
Given a homomorphism $f\colon G\to Q$ and a normalized
$2$-cocycle $c$ of $Q$, the pullback cocycle $f^*c$ is
defined by
\[
(f^*c)(g,h)=c(f(g),f(h)).
\]
\end{definition}
The corresponding cohomology class $f^*[c]$ represents
the pullback of the central extension associated with $c$
along $f$. In particular, $f$ admits a lifting along
$p\colon\widetilde Q_c\to Q$ if and only if $f^*[c]=0$.
We call the class $f^*[c]\in H^2(G;\mathbb Z)$ the
lifting obstruction associated with $f$ and $c$.

\begin{lemma}
Let $f\colon G\to Q$ be a homomorphism with left-orderable
kernel and let $c$ be a circular ordering of $Q$.
Then $\widetilde G_{f^*c}$ is left-orderable.
In particular, if $f^*[c]=0$, then $G$ is left-orderable.
\end{lemma}

\begin{proof}
Consider the homomorphism
\[
\widetilde f\colon\widetilde G_{f^*c}\to\widetilde Q_c,
\qquad (n,g)\mapsto(n,f(g)).
\]
Since $\ker\widetilde f\cong\ker f$ and
$\operatorname{im}\widetilde f$ is a subgroup of the
left-orderable group $\widetilde Q_c$, both groups are
left-orderable. Hence $\widetilde G_{f^*c}$ is left-orderable.

If $f^*[c]=0$, then the central extension associated
with $f^*c$ splits, and hence $G$ embeds into
$\widetilde G_{f^*c}$. Consequently, $G$ is left-orderable.
\end{proof}

Note that although the pullback of a circular ordering
need not be a circular ordering, we always have
\[
(f^*c)(g,h)\in\{0,1\}
\]
for all $g,h\in G$.

\begin{lemma}
Let $c$ be a circular ordering of a group $G$.
If two elements of $G$ commute, then any of their lifts
along the projection $p\colon\widetilde G_c\to G$
commute.
\end{lemma}

\begin{proof}
Since $\ker p=\langle z\rangle$ is central, it suffices
to prove the assertion for the lifts $s(g)$ and $s(h)$.

Suppose that $gh=hg$. Then
\[
\begin{aligned}
s(g)s(h)
&=z^{c(g,h)}s(gh)\\
&=z^{c(g,h)}s(hg)\\
&=z^{c(g,h)-c(h,g)}s(h)s(g).
\end{aligned}
\]
Consequently,
\[
[s(g),s(h)]=z^{c(g,h)-c(h,g)}.
\]
Since this commutator is central, for every positive
integer $m$ we have
\[
[s(g)^m,s(h)]
=[s(g),s(h)]^m
=z^{m(c(g,h)-c(h,g))}.
\]
On the other hand, $s(g)^m$ and $s(g^m)$ differ by
a central element. Since $g^m$ and $h$ commute, we obtain
\[
[s(g)^m,s(h)]
=[s(g^m),s(h)]
=z^{c(g^m,h)-c(h,g^m)}.
\]
Thus,
\[
m(c(g,h)-c(h,g))
=c(g^m,h)-c(h,g^m).
\]
Since $c$ takes values in $\{0,1\}$, the right-hand side
is bounded independently of $m$. Therefore,
$c(g,h)=c(h,g)$, and hence $[s(g),s(h)]=e$.
\end{proof}

The preceding lemma allows us to establish additivity
of lifting obstructions for homomorphisms with commuting
images.

\begin{proposition}
Let $c$ be a circular ordering of a group $Q$ and let
$f_1,\ldots,f_n\colon G\to Q$ be homomorphisms with
\[
[f_i(g),f_j(h)]=e
\]
for all distinct $i,j\in[n]$ and all $g,h\in G$. Then the map
\[
f\colon G\to Q,\qquad
f(g)=\prod_{i=1}^{n}f_i(g),
\]
is a homomorphism satisfying
\[
f^*[c]=\sum_{i=1}^{n}f_i^*[c].
\]
\end{proposition}

\begin{proof}
It suffices to prove the assertion for $n=2$.
Since the images of $f_1$ and $f_2$ commute elementwise,
the map $f=f_1f_2$ is a homomorphism.

Consider the map
\[
t\colon G\to\widetilde Q_c,\qquad
t(g)=s(f_1(g))s(f_2(g)).
\]
By the preceding lemma, the images of $f_1$ and $f_2$
have commuting lifts in $\widetilde Q_c$. Therefore,
\[
\begin{aligned}
t(g)t(h)
&=s(f_1(g))s(f_2(g))s(f_1(h))s(f_2(h))\\
&=s(f_1(g))s(f_1(h))s(f_2(g))s(f_2(h))\\
&=z^{c(f_1(g),f_1(h))}s(f_1(gh)) z^{c(f_2(g),f_2(h))}s(f_2(gh))\\
&=z^{c(f_1(g),f_1(h))+c(f_2(g),f_2(h))}
  t(gh).
\end{aligned}
\]
Let $p\colon\widetilde Q_c\to Q$ be the canonical
projection and consider the pullback extension
\[
1\longrightarrow\mathbb Z
\xrightarrow{\iota}E\xrightarrow{q}G
\longrightarrow1,
\]
where
\[
E=\{(g,x)\in G\times\widetilde Q_c
\mid f(g)=p(x)\},
\]
and
\[
\iota(n)=(e,z^n),\qquad q(g,x)=g.
\]
Since
\[
p(t(g))=f_1(g)f_2(g)=f(g),
\]
the map $\sigma\colon G\to E$ given by
$\sigma(g)=(g,t(g))$ is well-defined and satisfies
$q\circ\sigma=\operatorname{id}_G$. Thus $\sigma$ is
a section of $q$. By the above computation,
\[
\begin{aligned}
\sigma(g)\sigma(h)
&=(gh,t(g)t(h))\\
&=(e,z)^{(f_1^*c+f_2^*c)(g,h)}\sigma(gh).
\end{aligned}
\]
Hence the cocycle associated with the section $\sigma$
is $f_1^*c+f_2^*c$. Since the pullback extension
represents the class $f^*[c]$, we obtain
\[
f^*[c]=f_1^*[c]+f_2^*[c].
\]
The general case follows by induction.
\end{proof}

\section{Additive families of lifting obstructions}

\begin{definition}
A $2$-cocycle $c\colon G\times G\to\mathbb Z$ is called
bounded if
\[
\|c\|_\infty:=\sup_{g,h\in G}|c(g,h)|<\infty.
\]
A family $\mathcal C$ of $2$-cocycles of $G$ is called
uniformly bounded if there exists a constant $M\geq0$
such that
\[
\|c\|_\infty\leq M
\]
for every $c\in\mathcal C$.
\end{definition}

Note that the family of all circular orderings of a group
is uniformly bounded with $M=1$. Moreover, for any
homomorphism $f\colon G\to Q$ and any bounded
$2$-cocycle $c$ of $Q$, we have
\[
\|f^*c\|_\infty\leq\|c\|_\infty.
\]
In particular, pullbacks of circular orderings form a
uniformly bounded family of $2$-cocycles, independently
of the choice of target groups and homomorphisms.

The following lemma establishes the finiteness property
of uniformly bounded families of $2$-cocycles that we
will use throughout this section.

\begin{lemma}\label{lem:bounded-finiteness}
Let $G$ be a group such that $H_1(G;\mathbb Z)$ and
$H_2(G;\mathbb Z)$ are finitely generated, and let
$\mathcal C$ be a uniformly bounded family of integral
$2$-cocycles of $G$. Then the set
\[
\{[c]\in H^2(G;\mathbb Z)\mid c\in\mathcal C\}
\]
is finite.
\end{lemma}
\begin{proof}
By the universal coefficient theorem, there is a short
exact sequence
\[
0\longrightarrow
\operatorname{Ext}_{\mathbb Z}^1(H_1(G;\mathbb Z),\mathbb Z)
\longrightarrow H^2(G;\mathbb Z)
\xrightarrow{\beta}
\operatorname{Hom}(H_2(G;\mathbb Z),\mathbb Z)
\longrightarrow 0,
\]
where $\beta$ is given by the evaluation pairing
\[
\beta([c])([u])=\langle[c],[u]\rangle.
\]
Since $H_1(G;\mathbb Z)$ is finitely generated,
$\operatorname{Ext}_{\mathbb Z}^1(H_1(G;\mathbb Z),\mathbb Z)  \cong \ker\beta$ is finite.

Let $[u_1],\ldots,[u_r]$ be a generating set of
$H_2(G;\mathbb Z)$ and choose representatives $u_i$
in the bar complex of $G$. Write
\[
u_i=\sum_{j=1}^{m_i}a_{ij}[g_{ij}\mid h_{ij}],
\qquad a_{ij}\in\mathbb Z.
\]
Since $\mathcal C$ is uniformly bounded, there exists
a constant $M\geq0$ such that $\|c\|_\infty\leq M$
for every $c\in\mathcal C$. Therefore,
\[
\begin{aligned}
|\beta([c])([u_i])|
&=|\langle c,u_i\rangle|\\
&=\left|\sum_{j=1}^{m_i}
a_{ij}c(g_{ij},h_{ij})\right|\\
&\leq M\sum_{j=1}^{m_i}|a_{ij}|.
\end{aligned}
\]
Thus, for each $i$, the integer $\beta([c])([u_i])$
takes only finitely many values as $c$ ranges over
$\mathcal C$. Since a homomorphism
$H_2(G;\mathbb Z)\to\mathbb Z$ is determined by its
values on the generators $[u_1],\ldots,[u_r]$, the set
\[
\{\beta([c])\mid c\in\mathcal C\}
\]
is finite. The finiteness of $\ker\beta$ now implies
that the set
\[
\{[c]\mid c\in\mathcal C\}
\]
is finite.
\end{proof}
In particular, the assumptions of
Lemma~\ref{lem:bounded-finiteness} are satisfied by
every finitely presented group, since such a group
admits a classifying space with finite $2$-skeleton.

Recall that a group $G$ is left-orderable if and only if
for every finite subset
$\{g_1,\ldots,g_m\}\subseteq G\setminus\{e\}$ there exist
$\varepsilon_1,\ldots,\varepsilon_m\in\{-1,1\}$ such that
the subsemigroup generated by
$g_1^{\varepsilon_1},\ldots,g_m^{\varepsilon_m}$
does not contain the identity
(see \cite[Theorem~1.48]{ClayRolfsen2016}).
The following lemma is a consequence of this criterion.

\begin{lemma}\label{lem:factorization}
A group $G$ is left-orderable if and only if every
homomorphism $u\colon P\to G$ from a finitely presented
group $P$ factors through a left-orderable group.
\end{lemma}

\begin{proof}
The necessity is immediate. Suppose that $G$ is not
left-orderable. By the above criterion, there exist
nontrivial elements $g_1,\ldots,g_m\in G$ such that
for every $\varepsilon=(\varepsilon_1,\ldots,\varepsilon_m)
\in\{-1,1\}^m$ there is a nonempty positive word
$w_\varepsilon$ satisfying
\[
w_\varepsilon(g_1^{\varepsilon_1},\ldots,
g_m^{\varepsilon_m})=e.
\]
Consider the finitely presented group
\[
P=\left\langle x_1,\ldots,x_m\ \middle|\
w_\varepsilon(x_1^{\varepsilon_1},\ldots,
x_m^{\varepsilon_m})=e,\quad
\varepsilon\in\{-1,1\}^m
\right\rangle
\]
and the homomorphism $u\colon P\to G$ defined by
$u(x_i)=g_i$.

Suppose that $u$ factors as
\[
P\xrightarrow{v}L\xrightarrow{q}G,
\]
where $L$ is left-orderable. Since $q(v(x_i))=g_i\neq e$,
we have $v(x_i)\neq e$ for every $i$. Fix a left ordering
of $L$ and choose $\varepsilon_i\in\{-1,1\}$ such that
$v(x_i)^{\varepsilon_i}>e$. Then
\[
w_\varepsilon(v(x_1)^{\varepsilon_1},\ldots,
v(x_m)^{\varepsilon_m})>e,
\]
which contradicts the defining relations of $P$.
\end{proof}

We now introduce families of lifting obstructions satisfying
the additivity relations discussed in the introduction.

\begin{definition}
Let $G$ be a group and let $[n]=\{1,\ldots,n\}$.
Suppose that for every nonempty subset $S\subseteq[n]$
we are given a circularly ordered group $(Q_S,c_S)$
and a homomorphism $f_S\colon G\to Q_S$.

Define a family of lifting obstructions
$(\omega_S)_{S\subseteq[n]}$ in $H^2(G;\mathbb Z)$
by putting
\[
\omega_S=
\begin{cases}
f_S^*[c_S], & S\neq\varnothing,\\
0, & S=\varnothing.
\end{cases}
\]
This family is called additive if
\[
\omega_S=\sum_{i\in S}\omega_{\{i\}}
\]
for every $S\subseteq[n]$.
\end{definition}

Note that the additivity condition is equivalent to
\[
\omega_{S\cup T}+\omega_{S\cap T}
=\omega_S+\omega_T
\]
for all $S,T\subseteq[n]$.

\begin{proposition}\label{prop:finite-criterion}
Let $(\omega_S)_{S\subseteq[n]}$ be an additive family
of lifting obstructions associated with homomorphisms
$f_S\colon G\to Q_S$ with left-orderable kernels for
all nonempty subsets $S\subseteq[n]$.
If
\[
\left|\{\omega_S\mid S\subseteq[n]\}\right|\leq n,
\]
then $G$ is left-orderable.
\end{proposition}

\begin{proof}
Consider the chain of subsets
\[
\varnothing=S_0\subset S_1\subset\cdots\subset S_n=[n],
\qquad S_k=\{1,\ldots,k\}.
\]
By the pigeonhole principle, there exist
$0\leq k<l\leq n$ such that
$\omega_{S_k}=\omega_{S_l}$.
By additivity,
\[
\omega_{S_l\setminus S_k}
=\omega_{S_l}-\omega_{S_k}=0.
\]
Since $S=S_l\setminus S_k$ is nonempty, the
homomorphism $f_S$ has left-orderable kernel.
Moreover, $f_S^*[c_S]=0$, and hence $G$ is
left-orderable.
\end{proof}

Combining the above argument with the finiteness property
of uniformly bounded families of cocycles, we obtain the
following criterion for left-orderability.

\begin{theorem}\label{thm:additive-criterion}
Let $G$ be a group. If for arbitrarily large $n$ there
exists an additive family of lifting obstructions
$(\omega_S)_{S\subseteq[n]}$ associated with
homomorphisms $f_S$ whose kernels are left-orderable
for all nonempty subsets $S\subseteq[n]$, then $G$
is left-orderable.
\end{theorem}

\begin{proof}
By Lemma~\ref{lem:factorization}, it suffices to show
that every homomorphism $u\colon P\to G$ from a finitely
presented group $P$ factors through a left-orderable group.

Since the cocycles $(f_S\circ u)^*c_S$ take values in
$\{0,1\}$, Lemma~\ref{lem:bounded-finiteness} implies
that their cohomology classes belong to a finite set
independent of the choice of the additive family.
This set also contains the zero class.
Thus, for sufficiently large $n$, the pigeonhole argument
of Proposition~\ref{prop:finite-criterion}, applied to
the additive family $(u^*(\omega_S))$, yields
\[
u^*(\omega_S)=0
\]
for some nonempty subset $S\subseteq[n]$.

Since $\omega_S=f_S^*[c_S]$, the homomorphism $u$
admits a lifting along the projection
\[
p_S\colon\widetilde G_{f_S^*c_S}\to G.
\]
The group $\widetilde G_{f_S^*c_S}$ is left-orderable
by left-orderability of $\ker f_S$. Hence $u$ factors
through a left-orderable group, and the assertion
follows.
\end{proof}

\section{Cubical diagrams of groups}
\label{sec:cubical-diagrams}

In this section, we consider cubical diagrams of groups
as a source of additive families of lifting obstructions.

\begin{definition}
An $n$-dimensional cube of groups is a functor
\[
X\colon\mathcal P([n])\to\mathbf{Grp},
\]
where $\mathcal P([n])$ is the partially ordered set of
subsets of $[n]=\{1,\ldots,n\}$ regarded as a category.
We denote the vertices and the structure homomorphisms
of the cube by
\[
Q_S=X(S),\qquad
\varphi_{S,T}\colon Q_S\to Q_T,
\]
respectively, for $S\subseteq T\subseteq[n]$.
\end{definition}

If all the structure homomorphisms are injective, we can
identify each vertex $Q_S$ with its image in the terminal
group $Q=Q_{[n]}$. In this case, the cube is determined
by a family of subgroups of $Q$ satisfying
\[
Q_S\leq Q_T
\]
whenever $S\subseteq T$. We call such a cube a cube
of subgroups of $Q$.

Suppose that $c$ is a circular ordering of $Q$.
For each $S\subseteq[n]$, denote by $c_S$
the circular ordering of $Q_S$ induced by $c$.
Thus, given homomorphisms
\[
f_S\colon G\to Q_S,\qquad
\varnothing\neq S\subseteq[n],
\]
we obtain a family of lifting obstructions
\[
\omega_S=f_S^*[c_S]\in H^2(G;\mathbb Z).
\]

As before, we put $\omega_\varnothing=0$.
In terms of the cubical diagram, additivity of the family
$(\omega_S)$ is equivalent to the vanishing of the
alternating sum of the obstruction classes on every
two-dimensional face, i.e.
\[
\omega_{S\cup\{i,j\}}
-\omega_{S\cup\{i\}}
-\omega_{S\cup\{j\}}
+\omega_S=0
\]
for all $S\subseteq[n]$ and distinct
$i,j\in[n]\setminus S$.
Indeed, the necessity follows directly from additivity,
while the sufficiency follows by induction on the
cardinality of $S$.

The following proposition provides a sufficient condition
for additivity of the lifting obstructions associated
with a cube of subgroups.

\begin{proposition}\label{prop:cubical-additivity}
Let $(Q_S)$ be an $n$-dimensional cube of subgroups
of a circularly ordered group $(Q,c)$. Let
\[
f_i\colon G\to Q_{\{i\}},\qquad i\in[n],
\]
be homomorphisms satisfying
\[
[f_i(g),f_j(h)]=e
\]
for all distinct $i,j\in[n]$ and all $g,h\in G$.
Then the maps
\[
f_S\colon G\to Q_S,\qquad
f_S(g)=\prod_{i\in S}f_i(g),
\]
where $\varnothing\neq S\subseteq[n]$, are homomorphisms
and give rise to an additive family of lifting obstructions.
\end{proposition}

\begin{proof}
Since $Q_{\{i\}}\leq Q_S$ for every $i\in S$, the map
$f_S$ takes values in $Q_S$. Moreover, since the images
of the homomorphisms $f_i$ commute pairwise elementwise,
$f_S$ is a homomorphism.

Denote by $\iota_{i,S}\colon Q_{\{i\}}\hookrightarrow Q_S$
the inclusion. Applying the additivity proposition of
Section~2 to the homomorphisms $\iota_{i,S}\circ f_i$,
we obtain
\[
\begin{aligned}
f_S^*[c_S]
&=\sum_{i\in S}(\iota_{i,S}\circ f_i)^*[c_S]\\
&=\sum_{i\in S}f_i^*\iota_{i,S}^*[c_S]\\
&=\sum_{i\in S}f_i^*[c_{\{i\}}].
\end{aligned}
\]
Thus, the family of lifting obstructions associated
with the homomorphisms $f_S$ is additive.
\end{proof}

Combining Proposition~\ref{prop:cubical-additivity}
with Theorem~\ref{thm:additive-criterion}, we obtain
the following criterion.

\begin{theorem}\label{thm:cubical-criterion}
Let $G$ be a group. Suppose that for arbitrarily large
$n$ there exists an $n$-dimensional cube of subgroups
of a circularly ordered group together with homomorphisms
\[
f_i\colon G\to Q_{\{i\}},\qquad i\in[n],
\]
whose images commute pairwise elementwise.
If the homomorphisms
\[
f_S\colon G\to Q_S,\qquad
f_S(g)=\prod_{i\in S}f_i(g),
\]
have left-orderable kernels for all nonempty subsets
$S\subseteq[n]$, then $G$ is left-orderable.
\end{theorem}

\begin{proof}
By Proposition~\ref{prop:cubical-additivity}, the
homomorphisms $f_S$ give rise to an additive family
of lifting obstructions. The assertion follows from
Theorem~\ref{thm:additive-criterion}.
\end{proof}

We conclude this section with two constructions of
cubical diagrams of groups.

\begin{example}
Let $Q_1,\ldots,Q_n$ be subgroups of a group $Q$.
Putting
\[
Q_S=\langle Q_i\mid i\in S\rangle,
\qquad Q_\varnothing=\{e\},
\]
we obtain a cube of subgroups with the structure maps
given by inclusions. If the subgroups $Q_i$ commute
pairwise elementwise, then
\[
Q_S=\prod_{i\in S}Q_i.
\]
In general, this product is not necessarily a direct
product.
\end{example}

\begin{example}\label{ex:direct-product-cube}
Given groups $Q_1,\ldots,Q_n$, put
\[
Q_S=\prod_{i\in S}Q_i,
\qquad Q_\varnothing=\{e\}.
\]
Together with the canonical coordinate inclusions,
these groups form an $n$-dimensional cube of subgroups
of the direct product $Q_1\times\cdots\times Q_n$.

Given homomorphisms $f_i\colon G\to Q_i$, the
corresponding homomorphisms
\[
f_S\colon G\to Q_S,\qquad
f_S(g)=(f_i(g))_{i\in S},
\]
where $\varnothing\neq S\subseteq[n]$, satisfy
\[
\ker f_S=\bigcap_{i\in S}\ker f_i.
\]
Consequently, if the kernels of the homomorphisms $f_i$
are left-orderable, then so are the kernels of all
the homomorphisms $f_S$ for nonempty $S\subseteq[n]$.
\end{example}

The latter construction will be used in the next section
to obtain criteria for left-orderability in terms of
circular orderability of direct products.

\section{Applications to direct products}
\label{sec:direct-products}

In this section, we apply the results of the preceding
section to direct-product cubes and obtain criteria for
left-orderability in terms of circular orderability of
direct products.

\begin{theorem}\label{thm:direct-products}
Let $G$ be a group. Suppose that for arbitrarily large
$n$ there exist groups $Q_1,\ldots,Q_n$ and homomorphisms
\[
f_i\colon G\to Q_i,\qquad i\in[n],
\]
with left-orderable kernels such that the direct product
$Q_1\times\cdots\times Q_n$ is circularly orderable.
Then $G$ is left-orderable.
\end{theorem}

\begin{proof}
Consider the direct-product cube
\[
Q_S=\prod_{i\in S}Q_i
\]
and the homomorphisms
\[
f_S\colon G\to Q_S,\qquad
f_S(g)=(f_i(g))_{i\in S}.
\]
Since
\[
\ker f_S=\bigcap_{i\in S}\ker f_i,
\]
the kernel of $f_S$ is left-orderable for every nonempty
subset $S\subseteq[n]$. Moreover, the images of the
homomorphisms $f_i$ in the direct product commute
pairwise elementwise. The assertion follows from
Theorem~\ref{thm:cubical-criterion}.
\end{proof}

As an immediate consequence, we obtain the following
criterion for left-orderability.

\begin{corollary}\label{cor:direct-powers}
For any group $G$, the following conditions are equivalent:
\begin{enumerate}
    \item $G$ is left-orderable;
    \item $G^n$ is circularly orderable for every positive
    integer $n$;
    \item $G^n$ is circularly orderable for arbitrarily
    large positive integers $n$.
\end{enumerate}
\end{corollary}

\begin{proof}
The implication $(1)\Rightarrow(2)$ follows from the
fact that left-orderability is preserved under taking
direct products and that every left-orderable group
is circularly orderable.

The implication $(2)\Rightarrow(3)$ is immediate.

The implication $(3)\Rightarrow(1)$ follows from
Theorem~\ref{thm:direct-products} by taking $Q_i=G$
and $f_i=\operatorname{id}_G$ for every $i\in[n]$.
\end{proof}

Corollary~\ref{cor:direct-powers} gives a negative answer
to Question~5.8 of \cite{ClayGhaswala2021}.

We now establish quantitative versions of the above
criterion. For a group $G$, denote by $A(G)$ the set
of cohomology classes in $H^2(G;\mathbb Z)$ admitting
a normalized $2$-cocycle representative taking values
in $\{0,1\}$. By the finiteness lemma of Section~3,
the set $A(G)$ is finite whenever $H_1(G;\mathbb Z)$
and $H_2(G;\mathbb Z)$ are finitely generated.

\begin{proposition}\label{prop:finite-direct-power}
Let $G$ be a group such that $A(G)$ is finite and put
$N=|A(G)|$. Then $G$ is left-orderable if and only if
$G^N$ is circularly orderable.
\end{proposition}

\begin{proof}
Suppose that $G^N$ admits a circular ordering $c$.
Consider the direct-product cube
\[
Q_S=\prod_{i\in S}G
\]
together with the diagonal embeddings
\[
f_S\colon G\hookrightarrow Q_S,\qquad
f_S(g)=(g)_{i\in S},
\]
for every nonempty subset $S\subseteq[N]$.

By Proposition~\ref{prop:cubical-additivity}, the
corresponding lifting obstructions
\[
\omega_S=f_S^*[c_S]
\]
form an additive family. Since each cocycle $f_S^*c_S$
takes values in $\{0,1\}$, we have $\omega_S\in A(G)$.
Moreover, $\omega_\varnothing=0\in A(G)$. Therefore,
\[
\left|\{\omega_S\mid S\subseteq[N]\}\right|\leq N.
\]
By Proposition~\ref{prop:finite-criterion}, the group
$G$ is left-orderable.

The converse is immediate.
\end{proof}

\begin{corollary}\label{cor:fg-homology}
Let $G$ be a group such that $H_1(G;\mathbb Z)$ and
$H_2(G;\mathbb Z)$ are finitely generated. Then $A(G)$
is finite, and $G$ is left-orderable if and only if
$G^{|A(G)|}$ is circularly orderable.
\end{corollary}

If the second integral cohomology group is finite,
we obtain the following explicit bound.

\begin{corollary}\label{cor:finite-cohomology}
Let $G$ be a group with finite $H^2(G;\mathbb Z)$
and put
\[
N=|H^2(G;\mathbb Z)|.
\]
Then $G$ is left-orderable if and only if $G^N$
is circularly orderable.
\end{corollary}

\begin{proof}
Since $A(G)\subseteq H^2(G;\mathbb Z)$, we have
$|A(G)|\leq N$. The assertion follows from
Proposition~\ref{prop:finite-direct-power} and the fact
that circular orderability is preserved under taking
subgroups.
\end{proof}

In the proof of Proposition~\ref{prop:finite-criterion},
we compare the lifting obstructions associated with
vertices along a maximal chain in the cube. Under an
additional assumption on the action of automorphisms
of $G$ on its second cohomology group, we can compare
obstruction classes associated with arbitrary vertices.
This allows us to obtain a logarithmic bound on the
dimension of a sufficient direct power.

\begin{theorem}\label{thm:logarithmic-bound}
Let $G$ be a group with finite $H^2(G;\mathbb Z)$.
Suppose that there exists an automorphism
$\varphi\colon G\to G$ such that
\[
\varphi^*=-\operatorname{id}_{H^2(G;\mathbb Z)}.
\]
Put
\[
N=\left\lfloor
\log_2|H^2(G;\mathbb Z)|
\right\rfloor+1.
\]
Then $G$ is left-orderable if and only if $G^N$
is circularly orderable.
\end{theorem}

\begin{proof}
Suppose that $G^N$ admits a circular ordering $c$.
Denote by
\[
\iota_i\colon G\hookrightarrow G^N
\]
the inclusion into the $i$-th coordinate and put
\[
\omega_i=\iota_i^*[c]\in H^2(G;\mathbb Z).
\]
For each subset $S\subseteq[N]$, put
\[
\omega_S=\sum_{i\in S}\omega_i.
\]
Since
\[
2^N>|H^2(G;\mathbb Z)|,
\]
the pigeonhole principle implies that there exist
distinct subsets $S,T\subseteq[N]$ such that
$\omega_S=\omega_T$. Consequently,
\[
\sum_{i\in S\setminus T}\omega_i
-\sum_{i\in T\setminus S}\omega_i=0.
\]

Consider the homomorphism
$f\colon G\to G^N$ given by
\[
f(g)=(f_1(g),\ldots,f_N(g)),
\]
where
\[
f_i(g)=
\begin{cases}
g, & i\in S\setminus T,\\
\varphi(g), & i\in T\setminus S,\\
e, & \text{otherwise}.
\end{cases}
\]
Since $S\neq T$, at least one of the coordinate
homomorphisms is an automorphism. Hence $f$ is injective.

By additivity of lifting obstructions and the assumption
on $\varphi$, we obtain
\[
\begin{aligned}
f^*[c]
&=\sum_{i\in S\setminus T}\iota_i^*[c]
+\sum_{i\in T\setminus S}(\iota_i\circ\varphi)^*[c]\\
&=\sum_{i\in S\setminus T}\omega_i
+\sum_{i\in T\setminus S}\varphi^*(\omega_i)\\
&=\sum_{i\in S\setminus T}\omega_i
-\sum_{i\in T\setminus S}\omega_i\\
&=0.
\end{aligned}
\]
Thus $f$ has trivial kernel and admits a lifting along
the ordering extension associated with $c$.
Consequently, $G$ is left-orderable.

The converse is immediate.
\end{proof}

\section{Orderability invariants of branched coverings}
\label{sec:branched-coverings}

The study of orderability of fundamental groups of
branched coverings is closely related to several problems
in low-dimensional topology, in particular to the
$L$-space conjecture. Examples of torsion-free
non-left-orderable groups arising as fundamental groups
of cyclic branched coverings were constructed by
Dabkowski, Przytycki and Togha
\cite{DabkowskiPrzytyckiTogha2005}.
Boyer, Gordon and Watson
\cite{BoyerGordonWatson2013} established that the
fundamental group of the double branched covering of
a nontrivial alternating knot is not left-orderable.
Circular orderability of fundamental groups of branched
coverings was studied by Ba and Clay in \cite{BaClay2025}.

In this section, we apply the results of the preceding
section to fundamental groups of cyclic branched
coverings and introduce numerical knot invariants
describing circular orderability of their direct powers.

For a knot $K\subset S^3$, denote by $\Sigma_n(K)$
the $n$-fold cyclic branched covering of $S^3$ along $K$.
Recall that the determinant of $K$ is defined by
\[
\det K=|\Delta_K(-1)|,
\]
where $\Delta_K(t)$ is the Alexander polynomial of $K$.
The determinant of a knot is always odd and satisfies
\[
\det K=|H_1(\Sigma_2(K);\mathbb Z)|
\]
(see \cite[Chapter~8, Section~D]{Rolfsen1976}).
In particular, $\Sigma_2(K)$ is a rational homology sphere.

\begin{theorem}\label{thm:determinant-criterion}
Let $K$ be a knot and put $G=\pi_1(\Sigma_2(K))$.
Then $G$ is left-orderable if and only if $G^N$
is circularly orderable, where
\[
N=\lfloor\log_2\det K\rfloor+1.
\]
\end{theorem}

\begin{proof}
Since $\Sigma_2(K)$ is a closed orientable rational
homology sphere, Poincar\'e duality and the universal
coefficient theorem imply that
\[
H_2(\Sigma_2(K);\mathbb Z)
\cong H^1(\Sigma_2(K);\mathbb Z)=0.
\]
By the Hopf exact sequence
\[
\pi_2(\Sigma_2(K))\longrightarrow
H_2(\Sigma_2(K);\mathbb Z)\longrightarrow
H_2(G;\mathbb Z)\longrightarrow0,
\]
we have $H_2(G;\mathbb Z)=0$. Consequently, the universal
coefficient theorem for group cohomology gives a
natural isomorphism
\[
H^2(G;\mathbb Z)\cong
\operatorname{Ext}_{\mathbb Z}^1
(H_1(\Sigma_2(K);\mathbb Z),\mathbb Z).
\]
In particular,
\[
|H^2(G;\mathbb Z)|=\det K.
\]

Let $\tau\colon\Sigma_2(K)\to\Sigma_2(K)$ be the
covering involution. Choosing a basepoint in its
fixed-point set, we obtain an automorphism
$\varphi=\tau_*$ of $G$. Recall that the covering
involution induces multiplication by $-1$ on
$H_1(\Sigma_2(K);\mathbb Z)$
(see \cite[p.~2143]{Hendricks2012}).
By naturality of the above isomorphism, we obtain
\[
\varphi^*=-\operatorname{id}_{H^2(G;\mathbb Z)}.
\]
The assertion now follows from
Theorem~\ref{thm:logarithmic-bound}.
\end{proof}

The results of Section~\ref{sec:direct-products}
motivate the following definition.

\begin{definition}
For a group $G$, put
\[
\sigma(G)=
\min\{m\geq1\mid G^m
\text{ is not circularly orderable}\},
\]
where $\sigma(G)=\infty$ if every finite direct power
of $G$ is circularly orderable.

For a knot $K$ and an integer $n\geq2$, define
\[
\sigma_n(K)=\sigma(\pi_1(\Sigma_n(K))).
\]
\end{definition}

Since the homeomorphism type of $\Sigma_n(K)$ is
determined by the knot type of $K$, the quantity
$\sigma_n(K)$ is a knot invariant.

By Corollary~\ref{cor:direct-powers}, we have
$\sigma_n(K)=\infty$ if and only if
$\pi_1(\Sigma_n(K))$ is left-orderable.
Moreover, $\sigma_n(K)=1$ if and only if
$\pi_1(\Sigma_n(K))$ is not circularly orderable.

Theorem~\ref{thm:determinant-criterion} gives the
following estimate.

\begin{corollary}\label{cor:sigma-determinant}
For any knot $K$ with $\sigma_2(K)<\infty$, we have
\[
\sigma_2(K)\leq\lfloor\log_2\det K\rfloor+1.
\]
\end{corollary}

In particular, the estimate holds for every nontrivial
alternating knot.

We now compute $\sigma_n$ for several knots.

\begin{example}
Let $U$ be the unknot. Since $\Sigma_n(U)\cong S^3$
for every $n\geq2$, we have
\[
\sigma_n(U)=\infty.
\]
\end{example}

\begin{example}
Let $K$ be a nontrivial two-bridge knot.
Its double branched covering is a lens space
\cite[Chapter~10, Section~C]{Rolfsen1976}, and hence
\[
\pi_1(\Sigma_2(K))
\cong\mathbb Z/(\det K)\mathbb Z.
\]
Since a finite group is circularly orderable if and
only if it is cyclic, we obtain
\[
\sigma_2(K)=2.
\]
In particular,
\[
\sigma_2(3_1)=\sigma_2(4_1)
=\sigma_2(5_1)=\sigma_2(5_2)=2.
\]
\end{example}

\begin{example}
Consider the torus knots $T(3,5)$ and $T(3,7)$.
Their double branched coverings are the Brieskorn
homology spheres $\Sigma(2,3,5)$ and $\Sigma(2,3,7)$,
respectively (see \cite[Lemma~1.1]{Milnor1975}).

The fundamental group of $\Sigma(2,3,5)$ is the
binary icosahedral group
\cite[Sections~3--4]{Milnor1975}.
Since it is finite and noncyclic, we have
\[
\sigma_2(T(3,5))=1.
\]

On the other hand, $\Sigma(2,3,7)$ is a Seifert
fibred manifold with infinite fundamental group
\cite[Section~6]{Milnor1975}.
By \cite[Theorem~1.2]{BaClay2025}, its fundamental
group is circularly orderable. Since
$\det T(3,7)=1$,
Theorem~\ref{thm:determinant-criterion} implies that
its fundamental group is left-orderable. Thus,
\[
\sigma_2(T(3,7))=\infty.
\]
Since $\det T(3,5)=\det T(3,7)=1$, this example
shows that $\sigma_2$ is not determined by the
determinant of a knot.
\end{example}

The following example demonstrates that $\sigma_n$
can take finite values greater than $2$.

\begin{example}
The three-fold cyclic branched covering of the
figure-eight knot $4_1$ is the Hantzsche--Wendt manifold
\cite{ChelnokovMednykh2022},
whose fundamental group $G$ is the Promislow group
\[
G=\langle a,b\mid
ab^2a^{-1}=b^{-2},\
ba^2b^{-1}=a^{-2}\rangle.
\]
Clay and Ghaswala \cite[Example~5.6]{ClayGhaswala2021}
showed that $G$ is not left-orderable, whereas $G^2$
is circularly orderable. Consequently,
$\sigma_3(4_1)\geq3$.

Abelianizing the above presentation, we obtain
\[
H_1(G;\mathbb Z)\cong
\mathbb Z/4\mathbb Z\oplus\mathbb Z/4\mathbb Z.
\]
Since the Hantzsche--Wendt manifold is a closed
orientable rational homology sphere, the same homological
argument as in the proof of
Theorem~\ref{thm:determinant-criterion} gives
\[
H^2(G;\mathbb Z)\cong
\mathbb Z/4\mathbb Z\oplus\mathbb Z/4\mathbb Z.
\]
By Corollary~\ref{cor:finite-cohomology}, we obtain
\[
3\leq\sigma_3(4_1)\leq16.
\]
\end{example}

Finally, we obtain an estimate for $\sigma_2$
in terms of the crossing number of a knot.

\begin{theorem}\label{thm:crossing-number}
Let $K$ be a nontrivial knot and let $\operatorname{cr}(K)$
denote its crossing number. If $\sigma_2(K)<\infty$, then
\[
\sigma_2(K)\leq\operatorname{cr}(K)-1.
\]
\end{theorem}

\begin{proof}
By Corollary~\ref{cor:sigma-determinant}, we have
\[
\sigma_2(K)\leq\lfloor\log_2\det K\rfloor+1.
\]
Thus, it suffices to show that
\[
\det K<2^{\operatorname{cr}(K)-1}.
\]

Let $D$ be a diagram of $K$ with $m=\operatorname{cr}(K)$
crossings. Recall that a state of $D$ is obtained by
choosing either an $A$- or a $B$-smoothing at each
crossing. Hence there are $2^m$ states of $D$, each
consisting of a collection of disjoint circles.

For a state $S$, denote by $a(S)$ and $b(S)$ the numbers
of $A$- and $B$-smoothings, respectively, and by $|S|$
the number of circles in $S$. The Kauffman bracket of
$D$ is given by the state sum formula
\cite{Kauffman1987}
\[
\langle D\rangle
=\sum_S A^{a(S)-b(S)}
(-A^2-A^{-2})^{|S|-1}.
\]

Recall that $\det K=|V_K(-1)|$
\cite[Section~1]{DasbachEtAl2010},
where $V_K(t)$ is the Jones polynomial of $K$. The Jones polynomial is
obtained from the Kauffman bracket by multiplying it
by the normalization factor $(-A^3)^{-w(D)}$, where
$w(D)$ is the writhe of $D$, and substituting $t=A^{-4}$.
Thus, evaluating the Kauffman bracket at $A=e^{\pi i/4}$,
for which the normalization factor has absolute value
$1$, we obtain
\[
\det K=\left|\langle D\rangle\big|_{A=e^{\pi i/4}}\right|.
\]

For this value of $A$, we have
\[
-A^2-A^{-2}=0.
\]
Therefore, every term in the state sum corresponding
to a state with more than one circle vanishes, and
\[
\begin{aligned}
\det K
&=\left|\sum_{|S|=1}
e^{\frac{\pi i}{4}(a(S)-b(S))}\right|\\
&\leq\sum_{|S|=1}
\left|e^{\frac{\pi i}{4}(a(S)-b(S))}\right|\\
&=\sum_{|S|=1}1
=|\{S\mid |S|=1\}|.
\end{aligned}
\]
It remains to estimate the number of states consisting
of exactly one circle.

Number the crossings of $D$ from $1$ to $m$.
Every state of $D$ is uniquely determined by a sequence
\[
S=(s_1,\ldots,s_m)\in\{A,B\}^m,
\]
where $s_i$ denotes the smoothing at the $i$-th crossing.

For each sequence
$(s_2,\ldots,s_m)\in\{A,B\}^{m-1}$, consider the pair
of states
\[
S_A=(A,s_2,\ldots,s_m),\qquad
S_B=(B,s_2,\ldots,s_m).
\]
Since every state belongs to exactly one such pair,
we obtain a partition of the set of all $2^m$ states
into $2^{m-1}$ disjoint pairs.

The states $S_A$ and $S_B$ differ only in the smoothing
at the first crossing. Changing this smoothing either
merges two circles into one or splits one circle into
two. Thus, each pair contains at most one state consisting
of exactly one circle. Since there are $2^{m-1}$ pairs,
we obtain
\[
|\{S\mid |S|=1\}|\leq 2^{m-1}.
\]
and therefore
\[
\det K\leq 2^{m-1}.
\]

Since the determinant of a knot is odd and $m>1$,
equality is impossible. Thus $\det K<2^{m-1}$.
It follows that
\[
\lfloor\log_2\det K\rfloor\leq m-2.
\]
Combining this inequality with the determinant estimate,
we obtain
\[
\sigma_2(K)
\leq\lfloor\log_2\det K\rfloor+1
\leq m-1
=\operatorname{cr}(K)-1.
\]
\end{proof}

The estimate in Theorem~\ref{thm:crossing-number}
is sharp. Indeed, for the trefoil knot $3_1$, we have
\[
\sigma_2(3_1)=2=\operatorname{cr}(3_1)-1.
\]

The above examples show that the invariants $\sigma_n$
attain the values $1$, $2$, $\infty$, as well as finite
values greater than $2$.
This motivates the following question.

\begin{problem}
Does every positive integer occur as a value of
$\sigma_n(K)$ for some knot $K$ and some integer
$n\geq2$?
\end{problem}

\section*{Use of AI tools}
The author used OpenAI's ChatGPT to assist with the development of proof strategies, the examination of mathematical arguments, and the preparation of the manuscript. The author takes full responsibility for its content and mathematical correctness.
\printbibliography
\end{document}